\documentclass[11pt,reqno]{amsart}
\usepackage[T1]{fontenc}
\usepackage{lmodern,amssymb,booktabs,microtype}
\usepackage[a4paper,textwidth=6.17in,textheight=9.22in,centering]{geometry}
\usepackage[hidelinks]{hyperref}
\newcommand{\FirstAuthor}{Jaiberth Porras Barrera}
\newcommand{\SecondAuthor}{Danny A. J. Gómez-Ramírez}
\newcommand{\ThirdAuthor}{Johan Heriberto Rúa}
\hypersetup{pdftitle={Fractional moments determine finite abelian groups, but the sum of element orders does not},pdfauthor={\FirstAuthor, \SecondAuthor, \ThirdAuthor}}
\newtheorem{mainthm}{Theorem}

\newtheorem{lemma}{Lemma}
\newtheorem{proposition}[lemma]{Proposition}
\theoremstyle{remark}
\newtheorem*{remark}{Remark}
\newcommand{\Q}{\mathbb{Q}}
\newcommand{\G}{G_\ast}
\newcommand{\HH}{H_\ast}
\newcommand{\doi}[2]{\href{https://doi.org/#1}{#2}}
\DeclareMathOperator{\lcm}{lcm}
\title[Element orders and fractional moments]{Fractional moments determine finite abelian groups, but the sum of element orders does not}
\author{\FirstAuthor}
\address{Universidad Nacional de Colombia, Sede Amazonia, Leticia, Colombia}
\email{jporras@unal.edu.co}

\author{\SecondAuthor}
\address{Chief Scientific Officer (CSO), Ananke Intelligence Inc., Ontario, Canada}
\email{DAJ.GomezRamirez@gmail.com}

\author{\ThirdAuthor}
 \address{Universidad de Antioquia, Medellín, Colombia}
 \email{heriberto.rua@udea.edu.co}
\date{}
\subjclass[2020]{Primary 20K01, 20D60; Secondary 13F30, 13C05}
\keywords{Finite abelian group, element order, fractional moment, LCM-group, discrete valuation ring}

\begin{document}
\begin{abstract}
We disprove a conjecture of T\u{a}rn\u{a}uceanu and Fodor by constructing two nonisomorphic finite abelian groups of the same order with equal sums of element orders. For every positive nonintegral rational $s=a/b$ in lowest terms,
the sum of the $s$-th powers of element orders determines a finite abelian
group of unknown order. For a nontrivial group it also determines $s$
within this range. For fixed $s$, the quotient of two such sums generates
over $\Q$ the field obtained by adjoining the $b$-th roots of exactly the
primes at which the Sylow subgroups are nonisomorphic. We also obtain
the corresponding result for order distributions of finite LCM-groups.
Over a discrete valuation ring with finite residue field, the analogous
moment of cyclic submodule sizes determines a finite-length module
for every positive rational exponent.
\end{abstract}
\maketitle

\section{Two recognition results}

For a finite group $G$, let $o(x)$ denote the order of $x\in G$ and put
\[
  \Psi_s(G)=\sum_{x\in G}o(x)^s,\qquad \psi(G)=\Psi_1(G).
\]
T\u{a}rn\u{a}uceanu and Fodor \cite[Corollary~5]{TF} proved that $\psi$
distinguishes abelian $p$-groups of a given order. They conjectured the
same for all finite abelian groups and verified it through order $100\,000$
\cite[Conjecture~6]{TF}. Write $C_m$ for the cyclic group of order $m$.

\begin{mainthm}\label{pair}
The abelian groups
\begin{align*}
 \G &= (C_{32}\times C_4^2\times C_2^7)\times C_9^4\times C_{49},\\
 \HH&= (C_{256}\times C_2^8)\times (C_9\times C_3^6)\times C_7^2
\end{align*}
have order $2^{16}3^8 7^2$, different exponents and
$\psi(\G)=\psi(\HH)=173\,109\,506\,110\,475$.
\end{mainthm}

Amiri \cite[Theorems~1.3 and~1.4]{A} asserted the conjecture and a
generalization to LCM-groups. On 24 November 2026 he withdrew the arXiv
preprint, reporting a verified counterexample to the main result \cite{W}.
The notice does not specify the groups, so it is unclear whether the
example in Theorem~\ref{pair} coincides with his.

Theorem~\ref{pair} raises a more specific question. When we multiply
the contributions of the Sylow subgroups, can we still tell at which
primes two groups differ? For the ordinary sum, a prime divisor of one
local contribution may reappear in a different one. We shall see that
taking square roots before summing already allows us to recover
precisely the primes where the groups differ.

Real powers of element orders occur in the inequalities of Garonzi and
Patassini \cite{GP}. For integral powers see, for instance,
\cite{CDP,DM,S}. Write $G_p$ for a Sylow $p$-subgroup, with $G_p=1$ if $p\nmid |G|$.

\begin{mainthm}\label{field}
Let $s=a/b>0$ with $\gcd(a,b)=1$ and $b\ge 2$. For finite abelian groups
$G,H$, set $D=\{p:G_p\not\cong H_p\}$. Then
\[
 \Q\left(\frac{\Psi_s(G)}{\Psi_s(H)}\right)
   =\Q\bigl(p^{1/b}:p\in D\bigr),\qquad
 \left[\Q\left(\frac{\Psi_s(G)}{\Psi_s(H)}\right):\Q\right]=b^{|D|}.
\]
\end{mainthm}

In particular, the quotient is rational precisely when $G\cong H$.
Thus either the sum or the average of the square roots of element orders
determines $G$, with no hypothesis on $|G|$. Indeed, equality of the averages makes
the quotient of the sums rational. In Section~\ref{modules} we return
to this question for modules, where equality of moments and rationality
of their quotient can have quite different consequences.

\section{The ordinary sum}

\begin{proof}[Proof of Theorem~\ref{pair}]
Multiplication gives the group orders. The exponents are $32\cdot9\cdot49=14\,112$
and $256\cdot9\cdot7=16\,128$, respectively. For an abelian $p$-group $P$
written additively, let $|P[p]|=p^r$, where $P[p]$ is the kernel of
multiplication by $p$. We use the recurrence of Jafarian Amiri and Amiri
\cite[Lemma~2.4]{JA},
\[
 \psi(P)=1-p+p^{r+1}\psi(pP).
\]
Indeed, each $y\in pP$ has $p^r$ preimages of order $p\,o(y)$ with just
one exception, the zero preimage of zero. In particular
$\psi(C_{p^k})=(p^{2k+1}+1)/(p+1)$. Applying the recurrence gives
\begin{center}
\small
\begin{tabular}{@{}clrl@{}}
\toprule
Sylow factor & Calculation & Sum & Factorization\\
\midrule
$G_{\ast,2}$ & $2^{11}(2^4\cdot43-1)-1$ & $1\,406\,975$ & $5^2\cdot167\cdot337$\\
$H_{\ast,2}$ & $2^{10}\cdot10\,923-1$ & $11\,185\,151$ & $157\cdot191\cdot373$\\
$G_{\ast,3}$ & $3^5(3^5-2)-2$ & $58\,561$ & $157\cdot373$\\
$H_{\ast,3}$ & $3^8\cdot7-2$ & $45\,925$ & $5^2\cdot11\cdot167$\\
$G_{\ast,7}$ & $7^2\cdot43-6$ & $2\,101$ & $11\cdot191$\\
$H_{\ast,7}$ & $7^3-6$ & $337$ & $337$\\
\bottomrule
\end{tabular}
\end{center}
Element orders multiply in direct products of groups of coprime orders,
so $\Psi_s$ is multiplicative on such products. The three factorizations
for each group have the same product, as required.
\end{proof}

The factor $337$, for instance, moves from the Sylow $2$-subgroup to the
Sylow $7$-subgroup. The example also settles the case $k=1$ of the
conjecture on elementary symmetric functions in \cite[Conjecture~1.1]{T}.
Adjoining the same abelian direct factor of order coprime to $42$ gives
infinitely many pairs.

\begin{remark}
The comparison in \cite[Theorems~1.2 and~3.7]{A} already fails at order
$72$. Put $U=C_9\times C_2^3$ and $V=C_3^2\times C_8$. All index-three
subgroups on the respective sides have types $C_3\times C_2^3$ and
$C_3\times C_8$, so any choices $N\le U$ and $M\le V$ of this index
minimize the required sums. Yet
\[
 \psi(U)=915<1075=\psi(V),\qquad
 \psi(U\setminus N)=810>774=\psi(V\setminus M).
\]
Here $\psi$ on a subset sums the orders of its elements. In the
proof of \cite[Theorem~3.7]{A}, the inference from $\exp(V)=\exp(M)$
would give the opposite comparison of coset sums. In fact each
nontrivial coset contributes $405$ on the left and $387$ on the right.
\end{remark}

\section{Recovering the local order counts}

Two groups have the same \emph{order type} if they have the same number
of elements of every order. A finite group is an \emph{LCM-group} if
$o(xy)$ divides $\lcm(o(x),o(y))$ for all $x,y$ in the group. We will
prove Theorem~\ref{field} for finite LCM-groups, taking $D$ to consist
of the primes where the Sylow subgroups have different order types.

In an LCM-group the elements of $p$-power order, including the identity,
form a normal subgroup. By Cauchy's theorem this is a $p$-group, hence
the unique Sylow $p$-subgroup. Thus the group is the direct product of
its Sylow subgroups. It follows that $D$ is empty exactly when the
order types agree. Indeed, orders multiply across the factors, and
elements of $p$-power order lie in $G_p$. In any such subgroup $P$, put
\[
  N_i(P)=|\{x\in P:x^{p^i}=1\}|,\qquad
  m_i(P)=N_i(P)-N_{i-1}(P) \quad(i\ge 0),
\]
where $N_{-1}(P)=0$. Thus $m_i(P)$ counts elements of order $p^i$. Each set counted by $N_i$ is a subgroup. If
$\exp P=p^e$, these subgroups increase strictly up to $i=e$, as witnessed
by powers of an element of order $p^e$. We allow $P=1$, with $e=0$.

The difficulty is that evaluating at $p^{a/b}$ combines all indices
in the same residue class modulo $b$. We first show that even a cyclic
shift and a common change of scale cannot conceal a difference between
the local counts.

For now let $T>1$ be any real number and $h\ge 2$ any integer. Split
the weighted sum into residue classes, with indices read modulo $h$,
\[
 W_k(P)=\sum_{\substack{i\ge 0\\i\equiv k\pmod h}}m_i(P)T^i .
\]

\begin{lemma}\label{shift}
Let $P,Q$ be Sylow $p$-subgroups of finite LCM-groups. If
$W_k(P)=c\,W_{k-r}(Q)$ for every $k$, some $c>0$ and some integer $r$,
then $P,Q$ have the same order type.
\end{lemma}

\begin{proof}
For $e>0$ at least $(1-1/p)|P|$ elements have order $p^e$. Indeed,
$N_{e-1}\le |P|/p$, and all elements of smaller order together
contribute at most $|P|T^{e-1}/p$ to the weighted sum. Thus $W_e(P)$ is the unique largest
coordinate, also when $e=0$. If $\exp Q=p^f$, then $e\equiv f+r\pmod h$.

Write $\rho=T^{-1}$ and define $X_j=N_{e-j}(P)/|P|$ for $0\le j\le e$
and $X_j=0$ thereafter. Define $Y$ similarly using $Q$ and $f$.
Both sequences start at $1$. Their nonzero entries are powers of $p$ with integer exponents, and $X_{j+1}\le X_j/p$, $Y_{j+1}\le Y_j/p$. Aligning the
largest coordinates gives positively proportional vectors with entries
\[
 F_k(X)=\frac{W_{e-k}(P)}{|P|T^e}
   =\sum_{\substack{j\ge 0\\j\equiv k\pmod h}}
       (X_j-X_{j+1})\rho^j
\]
and $F_k(Y)$ defined in the same way.

Suppose the sequences first differ at $t\ge 1$, say $X_t>Y_t$.
Then $Y_t\le X_t/p$ and $\Delta=X_t-Y_t\ge X_{t+1}$.
In class $t-1$ the first difference contributes $-\rho^{t-1}\Delta$.
All later terms of $X$ in this class start at $t-1+h\ge t+1$ and
their total unweighted mass is at most $X_{t+1}$. Hence
\[
 F_{t-1}(X)-F_{t-1}(Y)
 \le \rho^{t-1}(-\Delta+\rho^h X_{t+1})<0.
\]
In class $t$, the single mass $X_t-X_{t+1}$ covers the entire tail of
$Y$ from $t$ onward. Thus
\[
 F_t(X)-F_t(Y)\ge \rho^t(X_t-X_{t+1}-Y_t)\ge 0.
\]
Here $F_t(X)>0$, so the first inequality forces the proportionality
factor to be less than one and the second forces it to be at least one. Therefore $X=Y$. The last positive index recovers $e$,
and $X_e=1/|P|$ recovers the order. This gives every $N_i$ and $m_i$.
\end{proof}

\section{The field generated by the quotient}

With $a,b$ as in Theorem~\ref{field}, let $S$ be a finite set of primes,
$T_p=p^{a/b}$ and
$L=\Q(T_p:p\in S)$. We use two facts about real radicals
\cite[Corollary~3.10 and Theorem~3.13]{B}. For independence see also
\cite[Theorem~1.1]{CO}. The monomials
\begin{equation}\label{basis}
    \prod_{p\in S} T_p^{i_p},\qquad 0\le i_p<b,
\end{equation}
form a $\Q$-basis of $L$. Moreover, if $\alpha\in L$, then $\Q(\alpha)$
contains every monomial with nonzero coefficient in its basis expansion.

For completeness, let $\Q\subseteq K\subseteq L$ and let $u\in L^\times$
satisfy $u^b\in K$. If $d=[K(u):K]$, all conjugates of $u$ over $K$
have modulus $|u|$. The constant coefficient of its minimal polynomial
is real, hence equals $\pm u^d$. Thus $u^d\in K$ and the polynomial is
$X^d-u^d$. In particular the normalized trace from $L$ to $K$ kills
$u$ if $u\notin K$ and fixes it otherwise. Distinct monomials
in \eqref{basis} have irrational quotient by unique factorization and
$\gcd(a,b)=1$. Dividing a rational relation by one monomial and tracing
to $\Q$ isolates its coefficient. Since $T_p^b=p^a$, their span is a
finite-dimensional subalgebra of a field, hence a field.
Finally, tracing the expansion of $\alpha$ to $K=\Q(\alpha)$ leaves
$\alpha$ unchanged and deletes all monomials outside $K$. Independence
proves the second assertion.

\begin{proof}[Proof of Theorem~\ref{field} for LCM-groups]
Take $S=D$ and write
\[
 \alpha=\frac{\Psi_s(G)}{\Psi_s(H)}
   =\prod_{p\in D}\alpha_p,\qquad
 \alpha_p=\frac{\Psi_s(G_p)}{\Psi_s(H_p)}
   =\sum_{i\in I_p} d_{p,i}T_p^i ,
\]
where $I_p\subseteq\{0,\ldots,b-1\}$ and $d_{p,i}\in\Q^\times$.
The product expansion has one distinct monomial for each choice of
indices. Taking quotients of monomials that differ only at $p$ gives
\begin{equation}\label{diff}
  T_p^{i-j}\in\Q(\alpha)\qquad(i,j\in I_p).
\end{equation}

Fix $p\in D$ and put $T=T_p$, $P=G_p$, $Q=H_p$. We claim that
\[
           h=\gcd\bigl(b,\ i-j\ (i,j\in I_p)\bigr)=1.
\]
Otherwise all indices in $I_p$ lie in one class $r$ modulo $h$, so
$\alpha_p=T^r u$ with $u\in\Q(T^h)$. The powers $1,T,\ldots,T^{h-1}$
form a basis of $\Q(T)$ over $\Q(T^h)$, by grouping the $b$ powers of
$T$ according to their residues modulo $h$. In this decomposition
$W_k(P)$ lies in $T^k\Q(T^h)$. Comparing the components of
$\Psi_s(P)=\alpha_p\Psi_s(Q)$ gives
\[
                 W_k(P)=\alpha_p W_{k-r}(Q).
\]
Since $\alpha_p>0$, Lemma~\ref{shift} contradicts $p\in D$.

Now \eqref{diff}, $T_p^b\in\Q$ and B\'ezout's identity give
$T_p\in\Q(\alpha)$ for every $p\in D$. Since $\gcd(a,b)=1$, adjoining
$T_p$ is equivalent to adjoining $p^{1/b}$. The basis \eqref{basis}
gives the asserted degree, including degree one when $D$ is empty.
For $q\notin D$ prime, the same basis with $D\cup\{q\}$ shows that
adjoining $q^{1/b}$ increases this degree by a factor of $b$.

For an abelian $p$-group $P=\prod_j C_{p^{\lambda_j}}$ we have
$N_i(P)=p^{\sum_j\min(i,\lambda_j)}$. Hence
$\log_p(N_i/N_{i-1})$ counts the parts $\lambda_j\ge i$ for $i\ge 1$.
This recovers the isomorphism type and proves the abelian statement.
\end{proof}

The field formula also holds for $G\mapsto\Psi_s(G)/|G|^{1+s}$,
extending the normalization in \cite{CDP} to fractional powers.
The local quotient acquires a factor
$(pT_p)^{v_p(|H|)-v_p(|G|)}$, with $v_p$ the usual $p$-adic valuation.
This translates $I_p$ modulo $b$ and preserves the gcd of its differences
with $b$. Factors outside $D$ still cancel.

For distinct powers even the common Sylow factors can contribute to
the field. The following result only requires nilpotence.

\begin{proposition}\label{mixed}
Let $G,H$ be finite nilpotent groups and let $0<s<t$ be rational. Then
\[
 \Q\left(\frac{\Psi_s(G)}{\Psi_t(H)}\right)
 =\Q\bigl(\{p^s:p\mid |G|\}\cup\{q^t:q\mid |H|\}\bigr),
\]
where $p,q$ range over primes.
\end{proposition}

\begin{proof}
Write $s=u/m$, $t=v/m$ with a common denominator. Factor the quotient
$\alpha$ into local quotients $\alpha_p=\Psi_s(G_p)/\Psi_t(H_p)$
using nilpotence. When $m=1$ both fields are $\Q$, so take $m>1$ and use
\eqref{basis} for $1/m$ and all primes dividing $|G||H|$.
For each such $p$ put $T=p^{1/m}$. On $\Q(T)$ use the valuation
\[
 \nu\left(\sum_{i=0}^{m-1}c_iT^i\right)=
 \min_{c_i\ne0}\bigl(v_p(c_i)+i/m\bigr),\qquad \nu(0)=+\infty.
\]
For nonzero sums the minimum is unique by the fractional parts.
Thus the product of the two minimal terms gives the unique lowest
value in a product, even after reducing by $T^m=p$.

For every nontrivial $p$-group $P$, we have $m_1(P)\equiv-1\pmod p$,
since elements of order $p^i$ for $i\ge2$ come in sets of
$\varphi(p^i)$ generators. Thus $\nu(\Psi_s(P)-1)=s$, and likewise
for $t$. In particular $\nu(\alpha_p)=0$, so every $\alpha_p$ has nonzero constant term.
Taking constant terms at the other primes shows that all monomials
of $\alpha_p$ occur in $\alpha$. Hence the trace argument gives
$\alpha_p\in\Q(\alpha)$ together with each of its monomials.

If $p$ divides both orders, then $\nu(\alpha_p-1)=s$ since $s<t$.
The minimizing index in $\alpha_p-1$ is $u\bmod m$.
Applying the trace argument to this difference gives
$T^{u\bmod m}\in\Q(\alpha)$, hence $T^u=p^s\in\Q(\alpha)$. It then contains $\Psi_s(G_p)$ and, by division,
$\Psi_t(H_p)$. The latter expansion contains $T^{v\bmod m}$ with
positive coefficient, giving $p^t$ by the trace argument. If $p$
divides just one order, the corresponding moment is $\alpha_p$ or
its inverse, and the same argument gives the required power.
The reverse inclusion follows by multiplicativity.
\end{proof}

Thus for nontrivial finite abelian groups and positive nonintegral
rational $s,t$, a rational quotient $\Psi_s(G)/\Psi_t(H)$ forces $s=t$
by Proposition~\ref{mixed}, and then $G\cong H$ by Theorem~\ref{field}.

\section{Cyclic submodules over a discrete valuation ring}\label{modules}

Which part of the preceding argument survives a change of the ground
ring? In the spirit of the questions considered by G\'omez-Ram\'irez
and Boix \cite{GBD,GBF}, we start with the identity $o(x)=|\mathbb Z x|$.
It suggests measuring an element by the size of the cyclic submodule
it generates. For the ordinary sum on abelian $p$-groups, Jafarian
Amiri and Amiri \cite[Lemmas~2.4--2.6]{JA} recover the size of the first
torsion subgroup by a congruence. See also \cite{TF,S} for formulas for
element orders and their powers. We ask how precisely the difference
of two moments records the first discrepancy in the torsion filtration.

Let $R$ be a discrete valuation ring with uniformizer $\pi$ and residue
field of size $q=p^f$. For a finite-length $R$-module $M$ set
\[
 \Phi_s(M)=\sum_{x\in M}|Rx|^s,\qquad A_i(M)=|\ker(\pi^i:M\to M)|\quad(i\ge0).
\]
Thus $A_0(M)=1$. For $s=a/b$ in lowest terms, use the valuation $\nu$
on $\Q(p^{1/b})$ from Proposition~\ref{mixed}, with $\nu(p)=1$
(and $\nu=v_p$ if $b=1$).

\begin{mainthm}\label{local}
For fixed $R$ and any positive rational $s=a/b$ in lowest terms,
$\Phi_s(M)$ determines $M$ up to isomorphism and, if $M\ne0$, also
determines $s$. For $M\not\cong N$ let $t$ be the least index with
$A_t(M)\ne A_t(N)$. Then
\begin{align}
 \nu\bigl(\Phi_s(M)-\Phi_s(N)\bigr)
 &= f\bigl(st+\log_q\min\{A_t(M),A_t(N)\}\bigr),\label{distance}\\
 \Q\bigl(\Phi_s(M)/\Phi_s(N)\bigr)
 &=\Q(p^{1/d}),\qquad d=b/\gcd(b,f).\label{localfield}
\end{align}
\end{mainthm}

\begin{proof}
By the structure theorem, $M\simeq\bigoplus_j R/(\pi^{\lambda_j})$.
On each summand the kernel of $\pi^i$ has length $\min(i,\lambda_j)$.
Consequently
\[
 A_i(M)=q^{\sum_j\min(i,\lambda_j)},\qquad
 r_i(M):=\log_q\frac{A_i(M)}{A_{i-1}(M)}=\#\{j:\lambda_j\ge i\}\quad(i\ge1).
\]
The $r_i$ recover the partition, so $t$ exists. An element first
killed by $\pi^i$ has annihilator $(\pi^i)$, hence $|Rx|=q^i$. With
$T=q^s$ we obtain the finite sum
\[
 \Phi_s(M)=1+\sum_{i\ge1}(A_i(M)-A_{i-1}(M))T^i.
\]
Write $\min\{A_t(M),A_t(N)\}=q^h$. At $i=t$ the coefficient in the
difference is $\pm q^h(q^u-1)$ for some integer $u>0$, of valuation
$fh$. At every $i>t$ all four kernel sizes entering the coefficient
are powers of $q$ divisible by $q^h$. Since $\nu(T)=fs>0$, the term
at $t$ is the unique term of least valuation. This proves
\eqref{distance} and injectivity for fixed $s$.

If $M\ne0$, comparison with the zero module gives $t=1$, $h=0$ and
$\nu(\Phi_s(M)-1)=fs$. For two candidate exponents take a common
denominator $m$ and compute both valuations in $\Q(p^{1/m})$.
Equality thus forces the same exponent, while only the zero module
has moment one.

Finally, $P_M=\prod_j(C_{p^{\lambda_j}})^f$ has $N_i(P_M)=A_i(M)$,
so $\Phi_s(M)=\Psi_{fs}(P_M)$. Distinct partitions remain distinct
after repeating each part $f$ times. Since $fs$ has reduced denominator
$d$, Theorem~\ref{field} gives \eqref{localfield} for $d>1$.
For $d=1$ both moments are integers.
\end{proof}

\noindent\emph{Recovering the partition.}
Even when $b\mid f$, the moment admits a direct inversion. Put
$B_i=\Phi_s(\pi^i M)$. Multiplication by $\pi$ on $\pi^{i-1}M$ has
kernel of size $q^{r_i(M)}$. Indeed, each summand of length at least $i$ contributes one residue
field to this kernel. For $x\ne0$ we have $|Rx|=q|R\pi x|$.
Summing over the fibers and correcting the contribution of zero gives
\[
 B_{i-1}-1+T=Tq^{r_i(M)}B_i,\qquad
 r_i(M)=\nu(B_{i-1}-1+T)/f-s .
\]
Here $\nu(B_i)=0$ since all terms beyond $1$ have positive valuation. Starting with
$B_0$, compute $r_i$ and then $B_i$ until $B_i=1$, equivalently
$\pi^iM=0$. Thus no bound on the length is required.

\smallskip
\noindent\emph{Jordan blocks.}
Let $U$ be nilpotent on a finite-dimensional $\mathbb F_q$-space $V$.
With $X$ acting as $U$, every series in $\mathbb F_q[[X]]$ acts by
a finite sum. The cyclic submodule of $v$ is its Krylov space
$K_U(v)=\langle v,Uv,U^2v,\ldots\rangle_{\mathbb F_q}$.
In the language of subspace profiles \cite{Ram}, a line spanned by
$v\ne0$ has $\dim K_U(v)$ successive increments equal to one before
stabilizing (see also \cite{BGL} for the module interpretation).
Instead of counting lines of each profile separately, one can recover
the Jordan type from
\[
 B_0=\sum_{v\in V}q^{s\dim K_U(v)}.
\]
Indeed, each summand $R/(X^\lambda)$ gives one block of size $\lambda$, so
$r_i-r_{i+1}$ counts the blocks of size exactly $i$. For example,
over $\mathbb F_2$ with $s=1$, $B_0=23$ gives $B_1=3$, $B_2=1$
and $(r_1,r_2,r_3)=(2,1,0)$, hence blocks of sizes $2$ and $1$.

\smallskip
\noindent\emph{Polynomial rings.}
For modules over $\mathbb F_q[X]$ killed by a power of a fixed monic
irreducible $g$, localization at $(g)$ preserves cyclic submodules
and isomorphism types, since every polynomial prime to $g$ is invertible
modulo that power. The residue field now has size $q^{\deg g}$.
The prime must be prescribed in general. The quotients by $(X)$ and
$(X-1)$ have different annihilators but both yield $1+(q-1)q^s$ for every $s$.

\section{Limits of the recognition result}

For a $p$-group $P$ put $f_P(X)=\sum_{i\ge 0}m_i(P)X^i$. To see why
positivity matters, take
$P=C_{p^4}\times C_p^2$ and $Q=C_{p^3}^2$. The formula for $N_i$ gives
\[
 f_P(X)-f_Q(X)=p^2(p-1)X(1-X)(1-p^3X^2).
\]
Thus $\Psi_{-3/2}(P)=\Psi_{-3/2}(Q)$ for every prime $p$.

\begin{proposition}
For each positive rational $s$, there are two finite $2$-groups of the
same order with different order types and equal $\Psi_s$.
\end{proposition}

\begin{proof}
Write $s=a/b$ with $a,b\ge 1$. Set
\[
 A=C_{2^b}\times C_{2^{b+2}}^a,\qquad
 B=C_{2^{b+1}}^2\times C_{2^{b+2}}^{a-1},\qquad M=|A|=|B|.
\]
For $0\le i\le b$ both counts are $2^{(a+1)i}$, and for $i\ge b+2$
both equal $M$. At $i=b+1$ the counts are $M/2^a$ and $M/2^{a-1}$,
respectively. Thus
$f_A(X)-f_B(X)=(M/2^a)X^{b+1}(X-1)$.

Form $U=A\rtimes C_2$ by inversion. For an involution $z\in B$ set
$V=(B\rtimes\langle t\rangle)/\langle zt^2\rangle$, where $t$ has
order four and acts by inversion. The subgroup factored out is central
of order two and meets $B$ trivially. Both groups have order $2M$.
Elements outside $A$ in $U$ square to $1$, while those outside $B$ in
$V$ square to $z$. Consequently
\[
 f_U(X)-f_V(X)=(M/2^a)X(X-1)(X^b-2^a).
\]
This polynomial is nonzero and vanishes at $2^s$.
\end{proof}

\smallskip
\noindent{\small\textbf{Use of AI.} ChatGPT (OpenAI) assisted with the research and writing. The authors take full responsibility for the paper.\par}

\end{document}